\documentclass[11pt]{amsart}
\usepackage[margin=1.1in]{geometry}
\usepackage{amsmath,amssymb,amsthm,enumitem}
\usepackage{xcolor}
\usepackage[normalem]{ulem}

\usepackage[colorlinks=true,linkcolor=blue,citecolor=blue]{hyperref}

\newtheorem{theorem}{Theorem}[section]
\newtheorem{proposition}[theorem]{Proposition}

\theoremstyle{remark}

\numberwithin{equation}{section}

\newcommand{\cP}{\mathcal{P}}

\newcommand{\cT}{\mathcal{T}}
\newcommand{\cB}{\mathcal{B}}
\newcommand{\fB}{\mathfrak{B}}
\newcommand{\Z}{\mathbb{Z}}

\newcommand{\PP}{\mathbb{P}}
\newcommand{\EE}{\mathbb{E}}
\newcommand{\re}{\operatorname{Re}}
\newcommand{\wh}[1]{\widehat{#1}}

\newcommand{\cQ}{\mathcal{Q}}

\title{The number of Carmichael numbers up to $x$}
\author{Andrew Granville with Claude}
\date{11 December 2026}

\begin{document}

\begin{abstract}
We give a second proof of  Erd\H os's conjecture that  $C(x)$, the number of Carmichael numbers up to $x$, is  $x^{1-o(1)}$
(after \cite{KKHH})  and show that Pomerance's more precise conjecture, that $C(x)=x^{1-\{1+o(1)\}\log\log\log x/\log\log x}$, follows 
from a good lower bound on the number of  primes $p$ for which $p-1$ is smooth.
\end{abstract}

\maketitle

\section{Introduction}


Recently a Lean file    \cite{KKHH} was posted on Github (with a summary on Hexagon) to justify a proof of the following.

\begin{theorem}\label{thm:main}
Let $C(x)$ be the number of Carmichael numbers up to $x$. Then $C(x)=x^{1-o(1)}$.
\end{theorem}

Here we have converted this into regular mathematics, re-jigged their argument, simplified and modified, to give another proof of Theorem~\ref{thm:main}.

The first proof \cite{AGP} that there are infinitely many Carmichael numbers used estimates for primes in arithmetic progressions to large moduli (and we now know that GRH holds), and estimates for
\[
\pi(x,y):=\# \{p\ \text{prime}:\  p\le x,\ P(p-1)\le y\big\}
\]
where $P(n)$ is the largest prime factor of $n$.  It is believed that if $x=y^u$ then 
\[
\pi(x,y)\sim \rho(u) \pi(x)
\]
in a wide range for $u$, where $\rho(u)$ is the Dickman-de Bruijn function. This asymptotic was proved by OpenAI in \cite{Op} for any fixed $u>0$. This and GRH is enough to prove 
$C(x)>x^{1/2-o(1)}$ using the argument in \cite{AGP}. Here we modify that argument with ideas from \cite{La} and deduce
Theorem \ref{thm:main} (in fact we only need the estimate $\pi(x,y)\geq x^{1-o(1)}$ in this range).

How small is the $o(1)$ in Theorem~\ref{thm:main}?  Pomerance \cite{Po} proved that
\[
C(X)\le X^{1-\{1+o(1)\}\ell(X)} \text{ where } \ell(X):=\frac{\log\log\log X}{\log\log X}.
\]
and   conjectured that this upper bound is the truth.  

According to Claude if all the steps in the proof in \cite{Op} are made explicit in the most naive way then we would have 
$\pi(y^u,y)\sim \rho(u) \pi(y)$ for $y\geq \exp_3( (2+o(1)) u \log u)$ (where $\exp_1=\exp$ and $\exp_{k+1}=\exp(\exp_k)$ for all $k\geq 1$).
This  implies that $
C(X)= X^{1-\{2+o(1)\} \frac{\log_5 X}{\log_4X} } $ unconditionally. Thanks to Gergely Harcos for suggesting to work this out.

The next two results are based on the conjecture $\pi(y^u,y) \geq \rho(u)\pi(y^u) y^{-o(1)}$ in a range for $u$.

\begin{theorem}\label{thm:quant}
Assume that $\pi(y^u,y) \geq \rho(u)\pi(y^u) y^{-o(1)}$ whenever $u= o(\frac{\log y}{\log\log y})$ with $u\to\infty$. Then
\[
C(X)\ \ge\ X^{1-(1+o(1))/u}.
\]
\end{theorem}

\begin{theorem}\label{thm:quant2}
Assume that $\pi(y^u,y) \geq \rho(u)\pi(y^u) y^{-o(1)}$ whenever $u=  \frac{A\log y}{\log\log y}$ for any fixed $A>0$. Then
\[
C(X)= X^{1-\{1+o(1)\}\ell(X)} ;
\]
that is, Pomerance's conjecture is true.
\end{theorem}

In our proof of all the Theorems we take $X:=y^{(1+2u^{-2})u^7y}$, though other values of $X$ are possible.

\subsection{Main technical result}

\begin{proposition}\label{prop:construction}
If  $u_0\le u\le\log y$   assume that $\pi(y^u,y) \geq \rho(u)\pi(y^u) y^{-o(1)}$. If 
$ X:=y^{(1+2u^{-2})u^7y}$ then
\[
\frac{\log C(X)}{\log X}\ \ge\ 1 -\frac{(1+o(1))}u-\frac{(1+o(1))\log u}{\log y} +O\bigg(\frac{1}{u^2} \bigg)
\]
\end{proposition}

\begin{proof} [Deduction of Theorem~\ref{thm:main}] Fix $\epsilon>0$ sufficiently small. 
Fix $u >3/\epsilon$ (the term $\log u/\log y\to0$ as $u$ is fixed). Then  $C(X)>X^{1-\epsilon}$  by Proposition \ref{prop:construction}, as the hypothesis holds according to OpenAI in \cite{Op}, and $X=y^{(1+2u^{-2})u^7y}$ takes every large value as $y$ varies.
\end{proof}

\begin{proof} [Deduction of Theorem~\ref{thm:quant}]
The hypothesis of Proposition \ref{prop:construction} holds by the hypotheses  of the Theorem, and $\frac{\log u}{\log y}\le \frac{\log\log y}{\log y}=o(\frac 1u)$, so that  $C(X)\geq X^{1-(1+o(1))/u}$ as claimed.
  \end{proof}

\begin{proof} [Deduction of Theorem  \ref{thm:quant2}]
If  $u= \frac{A\log y}{\log\log y}$ for some $A>0$  (and $X:=y^{(1+2u^{-2})u^7y}$, which takes every large value as $y$ varies) then  $\frac{\log u}{\log y}\sim\frac{\log\log y}{\log y}\sim \frac Au$, so that  $C(X)\geq X^{1-(1+o(1))(A+1)/u}$  
by Proposition \ref{prop:construction}, as its hypothesis holds by the hypotheses  of the Theorem.
We have
  \[
  \frac{A+1}u \sim  \frac{A+1}{A} \cdot \frac{\log\log y}{ \log y}\sim  \frac{A+1}{A} \cdot \frac{\log\log\log X}{\log\log X}.
  \]
and Theorem~\ref{thm:quant2} follows letting $A\to \infty$.
 \end{proof}


\section{The construction}

\begin{proof} [Proof of Proposition \ref{prop:construction}]  Let $m=u^6y$ and $Y=y^u$ so that $ X:=Y^{(1+2\delta)m}$ where $\delta=u^{-2}$. If $u_0$ is large   then so is 
 $y\ge e^{u}\ge e^{u_0}$.
 
Since $\pi(y^u,y) \geq \rho(u)\pi(y^u) y^{-o(1)}$  we deduce that $N:=|\cP|\geq \rho(u)\pi(y^u) y^{-o(1)} $ where
\[
\cP:=\big\{p\ \text{prime}:\ Y^{1/2}<p\le Y,\ P(p-1)\le y\big\},  
\]
and so $\log N/m\geq (u-1+o(1))\log y-\{1+o(1)\}u\log u$ as $\log (u\log y)\leq 2\log\log y$  and $\log m=\log y+6\log u$ (there are $o(N)$ primes $p\le Y^{1/2}$  so excluding them costs nothing).
Define 
\[
 L:=\operatorname{lcm}\{p-1:\ p\in\cP\},
\]
Now if $q^e|L$ then $q\leq y<Y^{1/2}$ and $q^e\leq Y$ so that   $\log L\le\pi(y)\log Y\sim uy$.  Let $k$ be the smallest  integer with
\[
  2^{k/2}> 100 \pi(Y)/N \qquad\text{and let}\qquad D:=L\,Y^{k}.
\]
Keep in mind that $k$ is a small positive integer, as 
\[
1\leq k \ll u\log u+o(\log y) =o(\log N)\leq u^4y=\delta m.
\]

Let $\mathcal X$ be the set of all primitive characters $\chi\ne1$ of conductor $\le D$ for which
\[
|\sum_{p\in\cP}\chi(p)|\ge \frac N3
\]
The  GRH gives that if  $\psi$ is a non-principal Dirichlet character modulo $q\leq D^2$  then  
\begin{equation}\label{E}
\Big|\sum_{p\le Y}\psi(p)\Big|\ \ll\ Y^{1/2} \log^2 DY \ll  Y^{1/2} y^{2+o(1)} =o(N)
\end{equation}
since $5\leq u\le y^{o(1)}$. If $\mathcal X=\{\chi_1,\dots,\chi_K\}$ choose complex numbers $c_i$ with
$|c_i|=1$ for which each $c_i\sum_{p\in\cP}\chi_i(p)$ is real, and so $\ge N/3$, and therefore
\[
\frac{KN}3\leq \sum_{i=1}^K c_i\sum_{p\in\cP}\chi_i(p)=\sum_{p\in\cP} \sum_{i=1}^K c_i\chi_i(p).
\]
 By the Cauchy--Schwarz inequality
\begin{align*}
\frac{K^2N}9&\le \frac 1N \Big(\sum_{p\in\cP}\Big|\sum_{i=1}^Kc_i\chi_i(p)\Big|\Big)^2
\le  \sum_{p\in\cP}\Big|\sum_{i=1}^Kc_i\chi_i(p)\Big|^2
\le  \sum_{p\le Y}\Big|\sum_{i=1}^Kc_i\chi_i(p)\Big|^2\\
&=  \sum_{i,j=1}^Kc_i\overline{c_j}\sum_{p\le Y}\chi_i\overline{\chi_j}(p)
\le   \sum_{i,j=1}^K\Big| \sum_{p\le Y}\chi_i\overline{\chi_j}(p)\Big| = K\pi(Y) + o(K^2N),
\end{align*}
 counting $\pi(Y)$ for the diagonal terms and $o(N)$ otherwise, and so  
\begin{equation}\label{fewX}
K=|\mathcal X|<10\,\pi(Y)/N.
\end{equation}

Let $\cQ$ be the set of primes in $(Y/2,Y]$, so that  
\[
 \sum_{q\in \cQ} \Big|\frac{1+\chi(q)}2\Big|^2
 \le\frac {|\cQ|} 2 + \frac 12 \re  \sum_{q\in \cQ}\chi(q) \le \Big( \frac 12 +O(Y^{-1/2}y^{2+o(1)}) \Big) |\cQ| 
\]
if $Y$ is sufficiently large, for each $\chi\in\mathcal X$
(with equality in the first step unless $q$ divides the conductor of $\chi$). Let $\cT$ be the set of $k$-tuples $(q_1,\dots,q_k)$ of distinct primes in $\cQ$, so that $|\cT|\ge|\cQ|^k(1-k^2/|\cQ|)\gtrsim |\cQ|^k$. Since every term is non-negative, taking the $k$th power of the last display gives
\[
\frac1{|\cT|}\sum_{(q_j)\in\cT}\ \prod_{j=1}^k \Big|\frac{1+\chi(q_j)}2\Big|^2\ \le\ \frac{1}{|\cT|}\bigg(\sum_{q\in\cQ}\Big|\frac{1+\chi(q)}2\Big|^2\bigg)^k\ \lesssim 2^{-k} ,
\]
as $kY^{-1/2}y^{2+o(1)}=o(1)$. Therefore, by the Cauchy--Schwarz inequality,
\[
\frac1{|\cT|}\sum_{(q_j)\in\cT}\ \prod_{j=1}^k \Big|\frac{1+\chi(q_j)}2\Big|\ \lesssim 2^{-k/2}.
\]
Summing over $\chi\in\mathcal X$ and choosing the tuple in $\cT$ that minimizes the sum, we obtain distinct $q_1,\dots,q_k\in\cQ$ with
\begin{equation}\label{kill}
\sum_{\chi\in\mathcal X}\ \prod_{j=1}^k\Big|\frac{1+\chi(q_j)}2\Big| \ \lesssim |\mathcal X| 2^{-k/2}  
< 10\frac{\pi(Y)}N 2^{-k/2}  
\ \le\ \frac1{10} ,
\end{equation}
 by the definition of $k$.

Now let
\[
L':=\operatorname{lcm}[L,\,q_1-1,\dots,q_k-1]\le D\qquad\text{and}\qquad H:=(\Z/L'\Z)^\times,
\]
and note that $\log 8|H|\leq \log 8D=\log L+k\log Y+O(1)\lesssim uy$.
Let
\[
\cP':=\{p\in\cP:\ p\nmid  q_j(q_j-1)\ \text{for all }j\}.
\]
Each $q_j-1<Y$ so has  at most one prime factor that is $>Y^{1/2}$, and therefore
\[
n:=|\cP'|\ \ge\ N-2k\ \sim N
\]
Moreover  the primes of $\cP'$ and the primes $q_1,\dots,q_k$ are
distinct, and each such prime $p$ satisfies
\begin{equation}\label{korselt}
p-1\ \text{divides}\ L'\qquad\text{and}\qquad p\ \text{does not divide}\ L' 
\end{equation}
 (Here $p\nmid L$ as $p>Y^{1/2}>y$, and $p\nmid q_j-1$ by the definition of $\cP'$. Also each $q_j\nmid L'$, since $q_j>Y/2>y$ and $q_j\nmid q_i-1$ as $q_i-1<Y<2q_j$; so all of these primes are units mod $L'$, and $q_j-1\mid L'$.)

Each non-principal character $\xi$   of $H$, is induced by a unique primitive character
$\chi\ne1$, whose conductor divides $L'$ and so is $\le D$.  If $\chi\notin\mathcal X$ then
\[
\sum_{p\in\cP'}\big(1-\re\xi(p)\big)\geq n - \Big|\sum_{p\in\cP}\chi(p)\Big|-2k \gtrsim  \frac23 N.
\]
 Let $\Xi$ be the set of those $\xi$ for which $\chi\in\mathcal X$.

 Let $\fB$ be the set of pairs $(B,K)$ with   $B\subseteq \cP',\ K\subseteq\{1,\dots,k\}$ and
$(1-\delta)m\le|B|\le(1+\delta)m$,
for which
\[
n_{B,K}:=\prod_{p_i\in B}p_i\prod_{j\in K}q_j\equiv 1 \pmod {L'}.
\]
This is squarefree and
  composite  and so it is a Carmichael number by
\eqref{korselt} and Korselt's criterion; and different pairs give different integers. 
Also $n_{B,K}\le Y^{(1+\delta)m+k}\le Y^{(1+2\delta)m}=X$ as
$k\le \delta m$ and so 
\[
C(X)\ge|\fB|.
\]

 Let $\cB$ be a random subset of $\cP'$,  containing each $i\in \cP'$ independently with probability $\rho:=m/n\in (0,\frac 12]$.
 If   $B\subset \cP'$ with $(1-\delta)m\le|B|\le(1+\delta)m$ then
\[
 \PP[\cB=B]=  \rho^{|B|}(1-\rho)^{n-|B|}\le  \rho^{|B|}\le  \Big(\frac mn\Big)^{(1-\delta)m}.
\]
Let $\mathcal K$ be a random subset of $\{1,\dots,k\}$
containing each $j$ independently with probability $\frac12$.  Therefore if $K\subset \{ 1,\dots,k\}$ then  $\PP[\mathcal K=K]=2^{-k}$ and so 
 if $(B,K)\in\fB$   then
$\PP[(\cB,\mathcal K)=(B,K)]\le2^{-k} (m/n)^{(1-\delta)m}$   so that 
\begin{equation}\label{ubound}
 \PP[(\cB,\mathcal K)\in\fB]\le|\fB|\,2^{-k}(m/n)^{(1-\delta)m}.
\end{equation}
By orthogonality of characters, the indicator function of the event 
$n_{\cB,\mathcal K}=1$ in $H$  is $|H|^{-1}\sum_{\chi\in\wh H}\chi(n_{\cB,\mathcal K})$, so
\begin{equation}\label{fourier}
\PP\big[n_{\cB,\mathcal K}=1\big]=\frac1{|H|}\sum_{\chi\in\wh H}\EE\,\chi(n_{\cB,\mathcal K})=\frac1{|H|}+\frac1{|H|}\sum_{\chi\ne1}\EE\,\chi(n_{\cB,\mathcal K}).
\end{equation}
Fix a non-principal $\chi$. Since $\chi(n_{\cB,\mathcal K})=\prod_{i\in \cP'}\chi(p_i)^{\mathbf 1_{i\in\cB}}\prod_{j=1}^k\chi(q_j)^{\mathbf 1_{j\in\mathcal K}}$ and the events $i\in\cB, j\in\mathcal K$ are all independent,
\[
\EE\,\chi(n_{\cB,\mathcal K})=\prod_{i\in \cP'}\big(1-\rho+\rho\,\chi(p_i)\big) \cdot\prod_{j=1}^k\frac{1+\chi(q_j)}2 ,
\]
and every factor here has absolute value $\le1$.

Now if  $|z|=1$ then 
\begin{align*}
|1-\rho+\rho z|^2&=(1-\rho)^2+\rho^2+2\rho(1-\rho)\re z=1-2\rho(1-\rho)(1-\re z) \\
& \leq 1- \rho(1-\re z) \leq \exp(-\rho(1-\re z))
\end{align*}
as $-2(1-\rho)\leq -1$ and $1-t\leq e^{-t}$ and so if $\chi\notin\Xi$ is non-principal then 
\[
\big|\EE\,\chi(n_{\cB,\mathcal K})\big|\le\exp\Big(-\frac \rho 2\sum_{i\in \cP'}\big(1-\re\chi(p_i)\big)\Big)\le  e^{-(\frac 13+o(1))m}\leq \frac1{8|H|},
\]
 since $\sum_{p\in\cP'}(1-\re\chi(p))\gtrsim \frac23 N$ and $\rho n=m$, and $\frac m3=\frac{u^5}3\cdot uy>2\log 8|H|$.
If $\chi\in\Xi$ then 
\[
\big|\EE\,\chi(n_{\cB,\mathcal K})\big|\le\prod_{j=1}^k\Big|\frac{1+\chi(q_j)}2\Big|
\]
Therefore, by
\eqref{fourier}  and \eqref{kill},
\[
\Big|\,\PP[n_{\cB,\mathcal K}=1]-\frac1{|H|}\,\Big|\ \le\ \frac1{|H|}\sum_{\chi\ne1}\big|\EE\,\chi(n_{\cB,\mathcal K})\big|\ \le\ \frac1{8|H|}+\frac1{8|H|} = \frac1{4|H|}.
\]

We can describe $|\cB|$ as follows: $\{ u_i: i\in \cP'\}$ are  independent random variables with $\PP[u_i=1]=\rho$ and $\PP[u_i=0]=1-\rho$, so that 
$|\cB|=u_1+\dots+u_n$ with expectation $m=n\rho$.   The Chernoff bounds (see \cite[Chapter~4]{MU}) give that for $0<\delta<1$  
\[
\PP\big[\,|\cB|\ge(1+\delta)m\big]\le e^{-\delta^2m/3} ,\qquad\PP\big[\,|\cB|\le(1-\delta)m\big]\le e^{-\delta^2m/2} .
\]
Now, here,  $\delta^2m=u^{2}y>4uy \gtrsim 4\log 8|H|$, so that $e^{-\delta^2m/2}<e^{-\delta^2m/3}\leq \frac1{8|H|}$ and therefore
\[
\PP[(\cB,\mathcal K)\in\fB] \ge\ \PP[n_{\cB,\mathcal K}=1]-\PP\big[\,|\cB|\notin[(1-\delta)m,(1+\delta)m]\,\big]\ \ge\ \frac1{|H|}- \frac1{4|H|}-2\cdot \frac1{8|H|}\ =\ \frac1{2|H|}.
\]
Combining this with \eqref{ubound} yields 
 \[
C(X)\geq |\fB|\ \ge\  \frac{2^{k-1}} {|H|} \Big(\frac nm\Big)^{(1-\delta)m}.
\]

We use   earlier bounds $\log  N/m \geq (u-1+o(1))\log y-\{1+o(1)\}u\log u$, and  
 $\log |H| \lesssim uy\leq m$, so that
\[
\begin{aligned}
\log C(X)\ &\ge\  (k-1)\log 2-\log|H|+(1-\delta)\,m\,\big( (u-1+o(1))\log y  - \{1+o(1)\}u\log u  \big)\\
&\geq\ (1-\delta)\,m\,\big( (u-1+o(1))\log y  - \{1+o(1)\}u\log u  \big) >0 
\end{aligned}
\]
as $\log|H|\lesssim uy=m/u^5$.
 We divide by $\log X=(1+2\delta)\,mu\log y$, and use that
$\frac{1-\delta}{1+2\delta}\ge1-3\delta=1-3u^{-2}$, to obtain
\[
\frac{\log C(X)}{\log X}\ \ge \ (1-3u^{-2})\,\,\big( (1-1/u+o(1/u))  - \{1+o(1)\}\frac{\log u}{\log y}  \big) 
\]
and the result follows as $\log u<u\leq \log y$.
\end{proof}

\subsection*{Acknowledgements} We thank Dimitris Koukoulopoulos and Gergely Harcos for useful comments.
This paper was based on \cite{KKHH}, but the proof has changed somewhat. Most of this was achieved in prompted discussions with Claude, though most of  the new ideas are mine.  Claude is better than me at finalizing details efficiently.

\end{document}